\documentclass{amsart}
\pdfoutput=1
\usepackage[utf8]{inputenc}
\usepackage{amsmath,calligra,mathrsfs}
\usepackage{amssymb}
\usepackage{amsthm}
\usepackage{tabularx}
\usepackage{hyperref}
\usepackage{tikz}
\usetikzlibrary{cd}
\usetikzlibrary{positioning}
\usetikzlibrary{graphs}
\everymath{\displaystyle}
\usepackage[hmargin = 1in,vmargin=1in]{geometry}

\newcommand{\Pn}{\mathbb{P}}

\newcommand{\Q}{\mathbb{Q}}
\newcommand{\An}{\mathbb{A}}

\usepackage{scalerel}
\usepackage{stackengine,wasysym}

\usepackage[hmargin = 1in,vmargin=1in]{geometry}
\usepackage[backend=biber, sorting=anyvt]{biblatex}
\renewbibmacro{in:}{%
  \ifentrytype{article}{}{\printtext{\bibstring{in}\intitlepunct}}}

\newtheorem{theorem}{Theorem}[section]

\newtheorem{lemma}[theorem]{Lemma}

\theoremstyle{definition}
\newtheorem{definition}[theorem]{Definition}

\theoremstyle{remark}

\usepackage{blindtext}
\usepackage{subfiles}
\usepackage{comment}
\usepackage{lipsum}
\usepackage{tikz,tkz-euclide}

\title{Eight lines on a Del Pezzo surface of degree one that are concurrent in a non-torsion point}
\author{Ronald van Luijk and Victor de Vries}
\date{July 2026}

\begin{document}

\maketitle

\begin{abstract}
We give an example of a Del Pezzo surface $S$ of degree $1$ over $\Q$ on which $8$ lines meet in a point that is not torsion on its fiber under the elliptic fibration that is induced by the anticanonical linear system of $S$.
\end{abstract}

\section{Introduction}
For a Del Pezzo surface $S$ of degree $1$, the anticanonical divisor $-K_S$ induces a rational map $\pi\colon S\dashrightarrow \Pn^1$ with a unique basepoint $O$. We will refer to the $-1$ curves on $S$ as \textit{lines}. We will see that there are exactly $240$ lines on $S$. Blowing up the basepoint $O$ of $\pi$ gives an elliptic surface $\mathcal{E}\to \Pn^1$ to which the strict transforms of the lines on $S$ provide sections. For convenience we will refer to the images of the fibers of $\mathcal{E}\to \Pn^1$ under the blow down $\mathcal{E}\to S$ as the `fibers' of $\pi\colon S\dashrightarrow \Pn^1$. The study of points that lie in the intersection of `many' lines on Del Pezzo surfaces goes back to Eckardt points on cubic surfaces, which are points that lie on $3$ lines. In characteristic $0$ or $p>5$, the maximum number of concurrent lines on a Del Pezzo surface of degree $1$ is $10$ \cite{Ronald-Rosa-Concurrent}.

It was shown in \cite{Desjardins_Winter_2025}, that if $9$ lines on $S$ pass through a point $P$, then $P$ is torsion on its fiber under $\pi\colon S\dashrightarrow \Pn^1$. In the same article it is shown that there exist examples of Del Pezzo surfaces $S$ on which $7$ lines meet in a point $P$, such that $P$ is not torsion on its fiber. The obvious question is now: What about the case in which $8$ lines meet in a point $P$; is this point $P$ necessarily torsion on its fiber? In this article we give an example of a Del Pezzo surface $S$ on which $8$ lines go through a point~$P$, such that $P$ is not torsion on its fiber.

\begin{theorem}\label{slogan}
There exists a Del Pezzo surface $S$ of degree $1$ over $\Q$ with $8$ lines meeting in a point $P$ such that $P$ is nontorsion on its fiber under the elliptic fibration induced by $-K_S$.
\end{theorem}

Such an $S$ can be constructed by blowing up $\Pn^2_{\Q}$ in the points $P_1,..,.P_8$ given in Definition \ref{Points}. The proof of the theorem is given at the end of the document.

No AI was used in obtaining these results or in writing this paper. We intend to replace this short article with a more extended version in the near future.

\section{Proof of the result}\label{Sectionexample/Q}
We say that $8$ points $R_1,\ldots ,R_8$ of $\Pn^2$ lie \textit{in general position} if no three of them are colinear, no six of them lie on a conic and no $8$ of them lie on a cubic that is singular in one of the $R_i$. We begin with the following lemma on Del Pezzo surfaces.

\begin{lemma}\label{DP1}
Let $R_1,\ldots ,R_8$ be points of $\Pn^2$ and let $X$ be the blowup of $\Pn^2$ in $R_1,\ldots ,R_8$. Then $X$ is a Del Pezzo surface of degree $1$ if and only if $R_1,\ldots R_8$ lie in general position. For $Y$ a Del Pezzo surface of degree~$1$ over a separably closed field $k$, there exist $R'_1,\ldots ,R'_8\in \Pn^2(k)$ such that $Y$ is isomorphic to the blowup of $\Pn^2$ in these points.
\begin{proof}
For the first statement see \cite[Surfaces de Del Pezzo II.3 Théorème 1]{Demazure}. For the second statement see \cite[Theorem 9.4.4]{Poonen}.
\end{proof}
\end{lemma}

We have the following lemma on existence and uniqueness of curves in $\Pn^2$.

\begin{lemma}\label{curvesP2}
Let $R_1,\ldots ,R_8$ be points of $\Pn^2$ that lie in general position. Let $i,j,k\in [1,\cdots,8]$ be distinct integers. The following curves in $\Pn^2$ exist and they are unique.
\begin{itemize}
    \item The line $L_{ij}$ through $R_i$ and $R_j$.
\item The conic $Q_{ijk}$ that passes through $R_n$ for all $n\notin \{i,j,k\}$.
    \item The cubic $C_{i}$ that passes through $R_n$ for all $1\leq n\leq 8$ and is singular in $R_i$.
    \item The quartic $V_{ijk}$ that passes through $R_n$ for all $1\leq n\leq 8$ and is singular in $R_i,R_j,R_k$.
    \item The quintic $P_{ij}$ that passes through $R_n$ for all $1\leq n\leq 8$ and is singular in $R_n$ for $n\notin \{i,j\}$.
    \item The sextic $S_i$ that is singular in $R_n$ for all $1\leq n\leq 8$ and has a triple point in $R_i$.
\end{itemize}
Moreover each such curve is integral.
\begin{proof}
First we prove that the curves exist. We may assume that we are working over an algebraically closed field $k$. We take variables $x,y,z$ on $\Pn^2$ and order them $x<y<z$. Consider the $k$-vector space $S_d$ of homogeneous polynomials of degree $d$ in $x,y,z$; it has dimension $\tfrac{(d+2)(d+1)}{2}$. For a nonzero point $Q\in \An^3(k)$ we have the evaluation map $Q^*:S_d\to k$. We also have the map $\partial_Q\colon S_d\to k^3$ that takes $f$ to $(\tfrac{\partial f}{\partial w}(Q))_w$ and we have the map $\partial^2_Q\colon S_d\to k^6$ that takes $f$ to $(\tfrac{\partial^2 f}{\partial v\partial w}(Q))_{v<w}$, where we have $v,w\in \{x,y,z\}$. Set $P\in \Pn^2(k)$ and let $Q$ be a lift of $P$ to $\An^3(k)\setminus \{0\}$. Then for $f\in S_d\setminus \{0\}$ we have: The point $P$ lies in $V(f)$ if and only if $Q^*(f)=0$. The curve $V(f)$ is singular in $P$ if and only if $\partial_Q(f)=0$ (indeed the condition on the partial derivatives of $f$ implies that we have $Q^*(f)=0$). The curve $V(f)$ has multiplicity at least $3$ in $P$ if and only if $\partial^2_Q(f)=0$. So we can conclude that all of the itemized curves in the lemma exist by counting dimensions. As an example, for an element $f\in S_4\setminus \{0\}$, the curve $V(f)$ passes through $R_n$ for all $1\leq n\leq 8$ and is singular in $R_1,R_2,R_3$ precisely when $f$ lies in the kernel of the linear map
\[\left(\prod_{i=1}^3\partial_{Q_i}\times\prod_{j=4}^8Q_j^*\right)\colon S_4\to \prod_{i=1}^3k^3\times\prod_{j=4}^8k.\]
Since $S_4$ has dimension $15$ and the right side has dimension $14$, there exists a nonzero $f$ in the kernel of this linear map.

Let $C\subset \Pn^2$ be a curve from the list, which lies in the linear system $L_1:=|dH-\sum m_iR_i|$, where $d$ is the degree of $C$ and $m_i$ is the multiplicity of $C$ at $R_i$. By Lemma \ref{DP1} the blowup $q \colon X\to \Pn^2$ in $R_1,\ldots R_8$ is a Del Pezzo surface of degree $1$. The strict transform $\tilde{C}$ of $C$ lies in the linear system $L_2:=|d q^*H-\sum m_i E_i|$ of $X$, where $E_i$ is the exceptional curve over $R_i$. Since the anticanonical divisor $-K_X$ of $X$ is $3q^*H-\sum E_i$, we check that for every $C$ from the list of the lemma we have $-K_X\cdot \tilde{C}=1$. Since $-K_X$ is ample, we obtain that $\tilde{C}$ is integral, so $C$ is integral. 

Since we have $\tilde{C}^2=-1$ and since $\tilde{C}$ is irreducible, the linear system $L_2$ is $0$-dimensional. The map $D\mapsto \tilde{D}$ gives an isomorphism $L_1\to L_2$, so $L_1$ is also $0$-dimensional. We conclude that $C$ is uniquely determined. 
\end{proof}
\end{lemma}

It is well known that a Del Pezzo surface of degree $1$ over a separably closed field has $240$ lines. This follows from the following lemma that describes the lines on a Del Pezzo surface of degree $1$. 

\begin{lemma}\label{lines}
Let $X$ be the blowup of $\Pn^2$ in the points $R_1,\ldots ,R_8$ that lie in general position. The lines on $X$ are the strict transforms of the curves in Lemma \ref{curvesP2} together with the exceptional curves $E_i$ over $R_i$.
\begin{proof}
See \cite[Theorem 26.2]{ManinCubicForms}.
\end{proof}
\end{lemma}

We define the surface $S$, which will be our example.

\begin{definition}\label{Points}
Let  $P_1,\ldots ,P_8$ be the $\Q$-points of $\Pn^2$ given by $P_1:=(1 : 0 : 1)$, $P_2:=(9 : 0 : 41)$, $P_3:=(13 : -60 : 57)$, $P_4:=(3 : -132 : 151)$,
   $P_5:=(0 : 1 : 1)$, $P_6:=(0 : -1 : 1)$, $P_7:=(-9 : 20 : 19)$, $P_8:=(-21 : -300 : 71)$. Let $S$ be the surface that is obtained by blowing up $\Pn^2$ in the points $P_1,\ldots ,P_8$.
\end{definition}

\begin{lemma}\label{genpos}
The surface $S$ is a Del Pezzo surface of degree $1$.
\begin{proof}
By Lemma \ref{DP1} it suffices to show that the points $P_1,\ldots ,P_8$ lie in general position. It is easy to verify that no three points are colinear.

Checking the conics and cubics also boils down to linear algebra. Let $Q_1,\ldots ,Q_8$ be lifts of $P_1,\ldots ,P_8$ to $\An^3\setminus~\{0\}$.
Let $[m_1,\ldots ,m_6]$ be the sequence of monomials $x^iy^jz^k$ of degree $2$ that are ordered lexicographically with $x<y<z$. If six points $P_{i_1},\ldots ,P_{i_6}$ lie on a conic $\sum a_km_k=0$, then the determinant of the $6$ by $6$ matrix $(m_k(Q_{i_j}))_{k,j}$ is zero (the kernel of the matrix contains $(a_k)_k$). We verify with the Magma code \cite{KleinArt} that for all choices of $P_{i_1},\ldots ,P_{i_6}$, the determinant of $(m_k(Q_{i_j}))_{j,k}$ is nonzero, so no six points in $\{P_1,\ldots ,P_8\}$ lie on a conic.

Let $[n_1,\ldots ,n_{10}]$ be the sequence of monomials $x^iy^jz^k$ of degree $3$ that are ordered lexicographically $x<y<z$. Suppose that $P_1,\ldots ,P_8$ lie on a cubic that is singular in $P_i$ and defined by the polynomial $F:=\sum b_k n_k$. This is equivalent to saying that we have $F(Q_j)=0$ for all $j\neq i$ and $\tfrac{\partial F}{\partial w}(Q_i)=0$ for $w\in \{x,y,z\}$. Let $M_i$ be the $10$ by $10$ matrix whose first $7$ rows are $(n_k(Q_j) : 1\leq k\leq 10)$ for $j\neq i$ and whose last three rows are $(\tfrac{\partial n_k }{\partial w_j}(Q_i) : 1\leq k\leq 10)$, where we have $w_1=x$, $w_2=y$ and $w_3=z$. The determinant of $M_i$ is zero since $(b_k)_k$ is in the kernel of $M_i$.

We verify with the Magma code \cite{KleinArt} that for all choices of $i$, the determinant of $M_i$ is nonzero, so there does not exist a cubic that passes through $P_1,\ldots ,P_8$ and which is singular at one of the $P_i$. We conclude that $P_1,\ldots ,P_8$ lie in general position, so $S$, being the blowup of $\Pn^2$ in these points, is a Del Pezzo surface of degree $1$.
\end{proof}
\end{lemma}

We make the following definition. 

\begin{definition}
Let $L_{ij}$ be the line in $\Pn^2$ that passes through $P_{i}$ and $P_j$. Let $Q_{ijk}$ be the conic in $\Pn^2$ that passes through all $P_n$ with $n\notin \{i,j,k\}$ and let $V_{ijk}$ be the quartic curve in $\Pn^2$ that passes through all $8$ points $P_n$ with singularities at $P_i$, $P_j$ and $P_k$. 
\end{definition}

By Lemma \ref{lines} these curves are well defined. We have the following lemma about some of these curves.

\begin{lemma}\label{concurrent}
The lines $L_{12}$, $L_{34}$, the conic $Q_{248}$, $Q_{237}$, $Q_{146}$, $Q_{135}$ and the quartics $V_{178}$, $V_{236}$ are all concurrent in the point $(-1:0:1)$. 
\begin{proof}
It is clear that the two lines contain $(-1:0:1)$, since they are the vanishing loci of the following polynomials.
\begin{align*}& L_{12}:\,y\\
&L_{34}:\,6x+7y+6z\end{align*}

With the Magma code \cite{KleinArt} we compute polynomials whose vanishing loci define the quadrics.

\begin{align*}&Q_{135}:123x^2 - 121xy + 6y^2 + 96xz - 21yz - 27z^2\\
&Q_{146}:123x^2 - 32xy + 9y^2 + 96xz + 18yz - 27z^2\\
&Q_{237}:9x^2 - 122xy + 9y^2 - 9z^2\\
&Q_{248}:3x^2 + 2xy + 3y^2 - 3z^2\\
\end{align*}
We see that all of these quadrics pass through $(-1:0:1)$.

With the Magma code \cite{KleinArt} we compute polynomials whose vanishing loci define the quartics.

\begin{align*}
V_{178}:\,&138375x^4 - 86028x^3y - 493438x^2y^2 + 75588xy^3 - 2241y^4 -
    168750x^3z + 317922x^2yz - 84522xy^2z \\& + 10422y^3z-
    108000x^2z^2
     - 221472xyz^2 + 32616y^2z^2 + 168750xz^3 -
    10422yz^3 - 30375z^4\\
V_{236}:\,& 287451x^4 + 141942x^3y + 298360x^2y^2 - 43134xy^3 + 2997y^4 -
    126198x^3z - 21564x^2yz - 94686xy^2z \\
    &+ 16848y^3z -273600x^2z^2
    + 74646xyz^2 + 10854y^2z^2 + 126198xz^3 -
    16848yz^3 - 13851z^4\end{align*}
We easily check that the point $(-1:0:1)$ lies on both quartics and thus the lemma is proven.
\end{proof}
\end{lemma}

Denote by $Q$ the unique inverse image in $S$ of $(-1:0:1)$ under the blowup of $\Pn^2$ in $P_1,\ldots ,P_8$. We can now prove the main theorem.

\begin{theorem}\label{maintheorem2}
Let $\pi\colon S\dashrightarrow \Pn^1$ be the rational map associated to the anticanonical linear system on $S$. Denote by $O$ the unique basepoint of $\pi$. The point $Q$ lies on a fiber $E$ of $\pi$ that is a smooth curve of genus~$1$. There are eight lines of $S$ passing through $Q$ and on the elliptic curve associated to $(E,O)$ the point $Q$ has infinite order.
\begin{proof}
Denote by $q\colon S\to \Pn^2$ the blowup in $P_1,\ldots ,P_8$. The anticanonical sheaf $-K_S$ of $S$ is given by $3q^*(H)- \sum E_i$, where we $E_i$ is the class of $q^{-1}(P_i)$ and $H$ is a hyperplane class of $\Pn^2$. We see that $q$ induces a one-to-one correspondence between curves in $|-K_S|$ and cubic curves in $\Pn^2$ that pass through~$P_i$ for $1\leq i\leq 8$. Consider the $1$-dimensional linear system $L\subset |3H|$ of $\Pn^2$ given by all cubics that pass through $P_1,\ldots ,P_8$. This linear system has $9$ basepoints and we verify with the Magma code \cite{KleinArt} that the basepoint not in $\{P_i\,:1\,\leq i\leq 8\}$ is $A:=(-9 : 20 : 19)$. So we have for the unique basepoint $O$ of $|-K_S|$ that $q(B)=A$. There exists a unique cubic curve~$C$ in $L$ that also passes through $(-1:0:1)$. With the Magma code \cite{KleinArt} we compute a polynomial
\[   123x^3 + 955x^2y + 401xy^2 - 39y^3 - 27x^2z + 94xyz -
    27y^2z - 123xz^2 + 39yz^2 + 27z^3\] whose vanishing locus is $C$.
We see that $C$ is a smooth curve, so for the strict transform $E$ of $C$ under $q$, the map $q|_{E}\colon E\to C$ is an isomorphism, so $q|_{E}\colon (E,O)\to (C,A)$ is an isomorphism of elliptic curves. By using the Magma code \cite{KleinArt}, we obtain that the point $(-1:0:1)$ on $C$ has infinite order. We conclude that the point $Q$ on the elliptic curve $(E,O)$ has infinite order. Since there are eight lines passing through $Q$ (the strict transforms under~$q$ of the curves in Lemma \ref{concurrent}) we conclude that the theorem holds.
\end{proof}
\end{theorem}

We obtain Theorem \ref{slogan} from the introduction as an immediate corollary.

\begin{proof}[Proof of Theorem \ref{slogan}]
Take $S$ as in Definition \ref{Points} and apply Theorem \ref{maintheorem2}.
\end{proof}
\printbibliography
\end{document}